\documentclass[12pt]{article}
\usepackage[margin=1in]{geometry}
\usepackage[T1]{fontenc}
\usepackage{lmodern,amsmath,amssymb,amsthm,microtype,needspace}
\usepackage[hidelinks]{hyperref}
\hypersetup{pdfauthor={Chong Shangguan},pdftitle={A tight lower bound for the Ramsey number r(4,t)}}
\newtheorem{theorem}{Theorem}[section]
\newtheorem{proposition}[theorem]{Proposition}
\newtheorem{lemma}[theorem]{Lemma}
\newcommand{\arx}[1]{\href{https://arxiv.org/abs/#1}{\mbox{arXiv:#1}}}
\title{A tight lower bound for the Ramsey number $r(4,t)$}
\author{Chong~Shangguan\thanks{Chong~Shangguan is with the Research Center for Mathematics and Interdisciplinary Sciences, Shandong University, Qingdao 266237, China, and the Frontiers Science Center for Nonlinear Expectations, Ministry of Education, Qingdao 266237, China. Email: \mbox{\texttt{theoreming@163.com}}}}
\date{}

\begin{document}
\maketitle

\begin{abstract}
We prove that $r(4,t)=\Omega(t^3/(\log t)^2)$, as conjectured by Mattheus and Verstra\"ete. This matches the classical upper bound of Ajtai, Koml\'os and Szemer\'edi up to a constant factor. Our proof is based on counting independent sets in a random $K_4$-free graph on the points of the dual split Cayley hexagon.
\end{abstract}

\section{Introduction}

For integers $s,t\ge2$, let $r(s,t)$ denote the least integer $n$ such that every graph on $n$ vertices contains either a clique of size $s$ or an independent set of size $t$. A central problem in Ramsey theory is to determine the order of $r(s,t)$ as $t$ tends to infinity with $s$ fixed. For recent surveys, see Morris~\cite{Morris} on graph Ramsey theory and Verstra\"ete~\cite{Ver} on the use of pseudorandom graphs in Ramsey theory. In this paper we consider the case $s=4$. Throughout the paper, $\log$ denotes the natural logarithm.

The classical bound $r(s,t)\le\binom{s+t-2}{s-1}$ of Erd\H{o}s and Szekeres~\cite{ES} gives $r(s,t)=O_s(t^{s-1})$ for fixed $s$. Ajtai, Koml\'os and Szemer\'edi~\cite{AKS} improved this to $r(s,t)=O_s(t^{s-1}/(\log t)^{s-2})$ for every fixed $s\ge3$. For $s=4$, Li, Rousseau and Zang~\cite{LRZ} obtained the upper bound $(1+o(1))t^3/(\log t)^2$. Recently, Ma and Yang~\cite{MY} improved the leading constant to $1/2$.

In 1961, Erd\H{o}s~\cite{Erdos61} proved that $r(3,t)=\Omega(t^2/(\log t)^2)$. In 1995, Kim~\cite{Kim} removed one logarithmic factor, establishing $r(3,t)=\Theta(t^2/\log t)$. More recently, Campos, Jenssen, Michelen and Sahasrabudhe~\cite{CJMS} proved that $r(3,t)\ge(1/3+o(1))t^2/\log t$, and Hefty, Horn, King and Pfender~\cite{HHKP} improved the constant to $1/2$.

For fixed $s\ge4$, the first moment argument of Erd\H{o}s~\cite{Erdos47} gives $r(s,t)=\Omega_s((t/\log t)^{(s-1)/2})$ when applied to a random graph with a suitable edge probability (see Spencer~\cite{Spencer75}). In 1977, Spencer~\cite{Spencer77} used the Lov\'asz local lemma to raise the exponent of $t/\log t$ to $(s+1)/2$. By analyzing the random $K_4$-free process, Bohman~\cite{Bohman} obtained $r(4,t)=\Omega(t^{5/2}/(\log t)^2)$. For every fixed $s\ge5$, Bohman and Keevash~\cite{BK} used the $K_s$-free process to improve Spencer's lower bound by a factor of $(\log t)^{1/(s-2)}$.

Mattheus and Verstra\"ete~\cite{MV} raised the exponent of $t$ in the lower bound for $r(4,t)$ from $5/2$ to $3$. Using the Hermitian unital and a sampling argument of Mubayi and Verstra\"ete~\cite{MuV}, they proved that $r(4,t)=\Omega(t^3/(\log t)^4)$. They conjectured that $r(4,t)=\Theta(t^3/(\log t)^2)$.

For each prime power $q\equiv2\pmod 3$, Han, Ihringer and Van Maldeghem~\cite{HIM} constructed a regular $K_4$-free graph on the $q^5$ points of an affine part of the dual split Cayley hexagon. It has degree $\Theta(q^4)$ and nonprincipal eigenvalues of absolute value $O(q^2)$. By a result of Mubayi and Verstra\"ete~\cite{MuV}, this construction yields $r(4,t)=\Omega(t^3/(\log t)^4)$. Han, Ihringer and Van Maldeghem~\cite[Remark~2.4]{HIM} also suggested using random bipartitions in the distance-four graph on all points of the hexagon, as in Conlon's construction of triangle-free pseudorandom graphs~\cite{Conlon}. We use a variant of these random bipartitions to construct the graph in which we count independent sets.

Brada\v c~\cite{Bradac} used ordered projective flags to prove that $r(s,t)=\Omega_s(t^{s-1}/(\log t)^{2s-4})$ for fixed $s\ge3$. This determines the exponent of $t$ for $s\ge5$. In this range, OpenAI~\cite{OAI5,OAI} subsequently determined the logarithmic exponent, proving that $r(s,t)=t^{s-1}/(\log t)^{s-2+o(1)}$.

Chen~\cite{Chen} and, independently, Lin and Zhang~\cite{LZ} proved that $r(4,t)=\Omega(r(5,t)\log t/t)$. Combined with the lower bound on $r(5,t)$ in~\cite{OAI5}, this gives $r(4,t)\ge t^3/(\log t)^{2+o(1)}$. The notes~\cite{Davis} report the lower bound $\Omega(t^3/((\log t)^2(\log\log t)^2))$ via ordered projective flags.

\subsection{Main results}

We prove the lower bound conjectured by Mattheus and Verstra\"ete~\cite[Conjecture~1]{MV}.

\begin{theorem}\label{thm:main}
There is an absolute constant $c>0$ such that $r(4,t)\ge ct^3/(\log t)^2$ for all sufficiently large integers $t$.
\end{theorem}

Together with the upper bound of Ajtai, Koml\'os and Szemer\'edi~\cite{AKS}, Theorem~\ref{thm:main} gives $r(4,t)=\Theta(t^3/(\log t)^2)$. In particular, it removes the factor $(\log\log t)^2$ in the denominator of the lower bound reported in~\cite{Davis}.

For a graph $G$ and a positive integer $k$, let $i_k(G)$ denote the number of independent sets of size $k$ in $G$. Mattheus and Verstra\"ete~\cite{MV} observed that their conjecture would follow if their $K_4$-free graph on the secants of the Hermitian unital in $\mathrm{PG}(2,q^2)$ had at most $(Cq^2/k)^k$ independent sets of size $k=\lceil cq\log q\rceil$ for some absolute constants $c,C>0$. We prove an analogous bound for a random $K_4$-free spanning subgraph of the distance-four graph on the points of the dual split Cayley hexagon of order $q$ (see Section~\ref{sec:cuts} for the construction).

\begin{theorem}\label{thm:count}
There are absolute constants $A_0,C>0$ such that for every sufficiently large odd power $q$ of two there exists a $K_4$-free graph $G$ on $1+q+\cdots+q^5$ vertices satisfying
\begin{equation}\label{eq:count}
i_k(G)\le \left(\frac{Cq^3}{k}\right)^k,\qquad k=\lceil A_0q\log q\rceil.
\end{equation}
Moreover, $G$ can be chosen to be regular of degree $d_G=q^3(q+1)/2$ with all nonprincipal eigenvalues of absolute value $O(q^2)$.
\end{theorem}

Since $q^2=\Theta(\sqrt{d_G})$, such a graph $G$ is optimally pseudorandom. For comparison, let $H$ be the explicit graph of Han, Ihringer and Van Maldeghem~\cite{HIM}. The estimate of Alon and R\"odl~\cite{AR}, in the form given by Mubayi and Verstra\"ete~\cite[proof of Theorem~6]{MuV}, yields $i_k(H)\le (Cq^3/k)^k$ for $k=\lceil Aq(\log q)^2\rceil$ with suitable absolute constants $A,C>0$. Theorem~\ref{thm:count} establishes the same bound for our graph $G$ at the smaller value $k=\lceil A_0q\log q\rceil$.

In both cases, random vertex sampling yields a $K_4$-free graph on $\Omega(kq^2)$ vertices with independence number less than $k$. Since $q=\Theta(k/(\log k)^2)$ in the former case and $q=\Theta(k/\log k)$ in the latter, the resulting lower bounds on $r(4,k)$ are $\Omega(k^3/(\log k)^4)$ and $\Omega(k^3/(\log k)^2)$, respectively.

\begin{proof}[Proof of Theorem~\ref{thm:main} assuming Theorem~\ref{thm:count}]
Choose the largest odd power $q$ of two such that $k=\lceil A_0q\log q\rceil\le t$. Thus $t=\Theta(q\log q)$ and $q=\Theta(t/\log t)$. Let $G$ be a graph given by Theorem~\ref{thm:count}. Retain each vertex of $G$ independently with probability $\pi=k/(2Cq^3)$, which is less than one for large $q$. By~\eqref{eq:count}, the expected number of independent $k$-sets in the induced subgraph is $\pi^ki_k(G)\le 2^{-k}$. By the Chernoff bound, with probability $1-o(1)$ at least $\pi|V(G)|/2$ vertices remain. Hence there exists a $K_4$-free graph on $\Omega(kq^2)=\Omega(t^3/(\log t)^2)$ vertices with no independent set of size $k$, and therefore none of size $t$.
\end{proof}

\subsection{Proof overview}

In the dual split Cayley hexagon, any two points $x,y$ at distance four are joined by a unique shortest path $x,\ell_x,z,\ell_y,y$ in the incidence graph. Han, Ihringer and Van Maldeghem~\cite[Definition~2.3]{HIM} restrict the vertex set to the points at distance six from a fixed point and color the lines meeting this set red or blue. Two vertices $x,y$ at distance four are adjacent in their graph if and only if $\ell_x$ and $\ell_y$ have different colors.

Our graph $G$ has all $n=1+q+\cdots+q^5$ points of the hexagon as vertices. For each point $z$ and each line $\ell$ through $z$, we pair the points of $\ell\setminus\{z\}$ using a fixed cyclic ordering of $\ell$. We assign opposite signs to the two points in each pair in a uniformly random order, independently over all pairs and all choices of $z,\ell$. Two points at distance four are adjacent if and only if they receive opposite signs at their midpoint. The possibility of making random choices at the midpoints was also raised in~\cite{DavisDiscussion}. Since $q$ is an odd power of two, $q\equiv2\pmod 3$, so the dual split Cayley hexagon contains no Kantor configuration~\cite[Proposition~4.1]{HIM}. Thus $G$ is $K_4$-free. The pairing makes $G$ regular. By separating the two positions in each pair, we obtain matrices whose nonzero entries are independent signs. A norm bound of Bandeira and van Handel~\cite{BvH} then gives the desired eigenvalue bound with high probability.

To count independent sets, we use a variant of the greedy algorithm of Kleitman and Winston~\cite{KW80,KW82}. We refer to Samotij~\cite{Sam} for a survey of the graph container method and to~\cite{BMS,ST} for its extensions to hypergraphs.

Fix an independent $k$-set $I$ and an ordering of the vertices to break ties. We repeatedly select a vertex of maximum degree in the remaining graph. If it belongs to $I$, record it and delete it together with all its neighbors. Otherwise delete only the selected vertex. We stop when the remaining set $R$ is sufficiently small or the maximum degree in $R$ is small compared with $|R|/q$. The set $F$ of recorded vertices, called the \emph{fingerprint} of $I$, determines $R$. Moreover, $I\setminus F\subseteq R$ and no edge joins $F$ to $R$.

Each time we record a vertex, we delete at least $c|R|/q$ vertices for some absolute constant $c>0$. Thus $f=|F|=O(q\log q)$. The eigenvalue bound gives $|R|=O(q^3)$ at termination. When $|R|=\Theta(q^3)$, we show that there are at most $\exp(O(q\log q))(q^3)^f/f!$ fingerprints of size $f$, although the graph has $\Theta(q^5)$ vertices. To do so, we construct a family of $\exp(O(q\log q))$ sets of size $O(q^3)$ and assign each $F$ to a member $W$ satisfying $|W\cap R|\ge |R|/4$.

Fix $f$ and $W$. Let $U$ consist of the vertices having no neighbor among $\lceil 200q\log q\rceil$ independent uniform draws from $W$. For each $F$ assigned to $W$, all draws lie in the corresponding $R$ with probability at least $\exp(-O(q\log q))$. Conditional on this event, $F\subseteq U$ and the draws are independent and uniform on $W\cap R$. By Proposition~\ref{prop:cuts}\textup{(i)}, all but $O(q^3)$ vertices have at least $|W\cap R|/(32q)$ neighbors in $W\cap R$. Each such vertex belongs to $U$ with conditional probability at most $q^{-25/4}$. Since $n=\Theta(q^5)$, a union bound gives $|U|\le Cq^3$ with high probability.

The unconditional distribution of $U$ depends only on $W$. We may therefore sum $\Pr(F\subseteq U,\ |U|\le Cq^3)$ over all $F$ assigned to $W$. Each term is at least $\exp(-O(q\log q))$, and the sum is at most $(Cq^3)^f/f!$ by counting the $f$-subsets of $U$ when $|U|\le Cq^3$. Summing over $W$ gives the desired bound. For smaller $R$, the saving in the number of ways to choose $I\setminus F$ compensates for the larger number of choices for $F$.

We now describe how to find $W$ when $|R|=\Theta(q^3)$. For each line $\ell$, include the set $D(\ell)$ of all points within distance three of $\ell$. If none of these sets contains at least half of $R$, Proposition~\ref{prop:cuts}\textup{(ii)} gives $S\subseteq R$ of size at least $|R|/3$ with few pairs at distance at most four. Moreover, at most $q^{1.8}$ points of $S$ lie within distance two of any point. It suffices to cover $90\%$ of $S$ by a single $W$.

For each point $y$, the set $H_y$ of points within distance four of $y$ is a hyperplane section in the Pl\"ucker embedding. The average of $q|S\cap H_y|/|S|$ over $y\in S$ is small, whereas this quantity is $1+o(1)$ for all but $o(n)$ points of the hexagon. A Poisson sample of mean size $q$ drawn uniformly from $S$ with replacement misses $H_y$ with probability $\exp(-q|S\cap H_y|/|S|)$. We use the indicators of these events to construct $W$. To bound the variance of the resulting statistic, we need to control, for each $y$, the number of points $z$ for which $|S\cap H_y\cap H_z|$ is large.

The key geometric observation is that for any four distinct points $z_1,\ldots,z_4$, there are only $O(q)$ points $x$ at distance four from each $z_i$ for which the four shortest paths from $x$ to the $z_i$ begin on distinct lines. We prove this in Section~\ref{sec:geom} by a rank calculation over $\mathbb F_q$. In Section~\ref{sec:over} we fix $y$ and form an auxiliary graph on the points $z$ for which $|S\cap H_y\cap H_z|$ is large. We join two such points if, for many $x\in S\cap H_y$, the shortest paths from $x$ to these two points both have length four and begin on the same line. We use Proposition~\ref{prop:four-lines} to bound the independence number of this graph by counting quadruples. We use the resulting intersection bounds in Section~\ref{sec:samples} to construct the family of sets $W$. Section~\ref{sec:count} completes the proof of Theorem~\ref{thm:count}.

\section{Geometry of the dual split Cayley hexagon}\label{sec:geom}

\subsection{Points, lines and distances}

Let $q=2^{2h+1}$, where $h$ is a positive integer. We use the following realization of the split Cayley hexagon over $\mathbb F_q$~\cite{Offer,HIM}. Its points are the points of the quadric in $\mathrm{PG}(6,q)$ defined by $Q_0(X)=X_0X_4+X_1X_5+X_2X_6+X_3^2=0$. Its lines are the projective lines on this quadric whose Pl\"ucker coordinates satisfy
\begin{equation}\label{eq:hex-lines}
p_{12}=p_{34},\quad p_{20}=p_{35},\quad p_{01}=p_{36},\quad p_{03}=p_{56},\quad p_{13}=p_{64},\quad p_{23}=p_{45}.
\end{equation}
Here the line spanned by $v,w\in\mathbb F_q^7$ is represented by $[v\wedge w]$, with $p_{ij}=v_iw_j-v_jw_i$. Interchanging points and lines gives the \emph{dual split Cayley hexagon}. Thus a point $x$ of the dual lies on a line $\ell$ if the original line representing $x$ contains the original point representing $\ell$.

In what follows, points and lines refer to the dual hexagon unless otherwise specified. Let $V$ be its point set. We identify a line with its set of incident points. The incidence graph has girth $12$ and diameter $6$, every point and line has degree $q+1$, and there are $n=1+q+\cdots+q^5$ points and as many lines~\cite{HIM}. Let $d$ denote distance in the incidence graph. Any two elements at distance less than six are joined by a unique shortest path. Elements at distance six are \emph{opposite}. Two points at distance two are \emph{collinear}. For $d(x,z)=4$, let $\ell_x(z)$ denote the first line on the shortest path from $x$ to $z$.

For points $c,y$ and a line $\ell$, let $B(c)=\{x\in V:d(x,c)\le2\}$, $H_y=\{x\in V:d(x,y)\le4\}$ and $D(\ell)=\{x\in V:d(x,\ell)\le3\}$. We call $B(c)$ the ball centered at $c$. Counting points at each distance gives $|B(c)|=q^2+q+1$ and $|D(\ell)|=(q+1)(1+q^2)$.

Let $\beta(v,w)=Q_0(v+w)-Q_0(v)-Q_0(w)$ and let $\Phi$ be the bilinear form on $\bigwedge^2\mathbb F_q^7$ given by $\Phi(v_1\wedge v_2,w_1\wedge w_2)=\det(\beta(v_i,w_j))_{i,j=1}^2$. Let $X,Z$ be the original lines representing $x,z\in V$. A point $[v]$ of $X$ is perpendicular to $Z$ if $\beta(v,w)=0$ for every vector $w$ representing a point of $Z$. The points of $X$ perpendicular to $Z$ are precisely those at distance at most three from $Z$~\cite[proof of Theorem~1.15]{Offer}. Thus $x,z$ are nonopposite if and only if $\Phi(x,z)=0$, where we use any nonzero Pl\"ucker representatives of $x,z$. In particular, $H_z$ is a hyperplane section of $V$. If $d(x,z)=4$, there is a unique point of $X$ perpendicular to $Z$, since the shortest path is unique. This point represents the line $\ell_x(z)$ of the dual.

For $i\in\{2,4\}$, let $\Gamma_i$ be the graph on $V$ in which two points are adjacent if their distance is $i$, and let $A_i$ be its adjacency matrix. By~\cite[Eqs.~(3)--(4)]{HIM}, $\Gamma_2$ is $q(q+1)$-regular and $\Gamma_4$ is $q^3(q+1)$-regular. On $\mathbf 1^\perp$, the eigenvalues of $A_2$ belong to $\{2q-1,-1,-q-1\}$ and those of $A_4$ have absolute value at most $q(q+1)$.

\subsection{Four distinct first lines}

The following proposition is the main geometric ingredient in the proof of Lemma~\ref{lem:over}.

\begin{proposition}\label{prop:four-lines}
For any four distinct points $z_1,\ldots,z_4\in V$, there are $O(q)$ points $x\in V$ such that $d(x,z_i)=4$ for every $i$ and the four lines $\ell_x(z_1),\ldots,\ell_x(z_4)$ are pairwise distinct.
\end{proposition}

To prove Proposition~\ref{prop:four-lines}, we count the ordered bases of the two-dimensional subspaces representing the points $x$. We use the following elementary bound on the number of common zeros of quadratic polynomials. For a polynomial $P$ over $\mathbb F_q$, its differential at $a$ is the linear form in $v$ given by the coefficient of $t$ in $P(a+tv)$.

\begin{lemma}\label{lem:quad}
Let $1\le r\le m$ and $\mathcal A\subseteq\mathbb F_q^m$. Suppose that for every $a\in\mathcal A$ there are $r$ polynomials of degree at most two that vanish on $\mathcal A$ and whose differentials at $a$ are linearly independent. Then $|\mathcal A|\le\binom mr\binom{2r}{r}q^{m-r}$.
\end{lemma}

\begin{proof}
For each $a\in\mathcal A$, choose $r$ coordinates on which the $r$ differentials remain linearly independent. Partition $\mathcal A$ according to the set of chosen indices and the values of the other $m-r$ coordinates. There are at most $\binom mr q^{m-r}$ classes. Fix a class and identify it with a subset of $\mathbb F_q^r$ by keeping the chosen coordinates.

For each $a$ in this class, substitute the fixed coordinates into the polynomials chosen for $a$. The resulting polynomial map $P$ vanishes on the class and has invertible Jacobian at $a$. Changing one coordinate at a time gives $P(X)-P(a)=M_a(X)(X-a)$, where the entries of $M_a$ have degree at most one. Indeed, the difference obtained by changing the $j$th coordinate from $a_j$ to $X_j$ is divisible by $X_j-a_j$. Taking the terms of degree one in $X-a$ shows that $M_a(a)$ is the Jacobian of $P$ at $a$.

It follows that $\det M_a$ is nonzero at $a$ and vanishes at every other point $b$ of the class, since $M_a(b)(b-a)=0$. Hence these determinants are linearly independent as $a$ varies over the class. They have degree at most $r$ in $r$ variables, so the class has size at most $\binom{2r}{r}$.
\end{proof}

We next show that the coordinates can be chosen so that the point $x$ in Proposition~\ref{prop:four-lines} is represented by a fixed line of the original hexagon. Let $e_0,\ldots,e_6$ be the standard basis vectors of $\mathbb F_q^7$.

\begin{lemma}\label{lem:coordinates}
For every line $X$ of the original hexagon, there is an invertible linear map of $\mathbb F_q^7$ preserving the hexagon and sending $X$ to $\langle e_0,e_6\rangle$.
\end{lemma}
\begin{proof}
Write a vector as $(u,c,u')$ with $u=(X_0,X_1,X_2)^{\mathrm T}$, $c=X_3$ and $u'=(X_4,X_5,X_6)^{\mathrm T}$. Interchanging $u,u'$ or replacing them by $gu,g^{-\mathrm T}u'$ for $g\in\mathrm{SL}_3(\mathbb F_q)$ preserves $Q_0$ and~\eqref{eq:hex-lines}. Indeed, for two generators $(u,c,u')$ and $(a,b,a')$, the line equations are $u\times a=ca'+bu'$ and $u'\times a'=ca+bu$, and $(gu)\times(ga)=g^{-\mathrm T}(u\times a)$. The following involution also preserves $Q_0$ and~\eqref{eq:hex-lines}, as one verifies by substitution using $p_{04}+p_{15}+p_{26}=0$ for every line on the quadric.
\begin{equation*}
(X_0,\ldots,X_6)\mapsto(X_0+X_5,X_1+X_4,X_2,X_3+X_2,X_4,X_5,X_6+X_2).
\end{equation*}

The line $X$ meets the hyperplane $X_3=0$ in at least one point $[(u,0,u')]$. Interchanging the two triples if necessary, assume $u\ne0$. Since $u\cdot u'=0$, a change of basis in $\mathrm{SL}_3(\mathbb F_q)$ sends this point to $[e_0]$ if $u'=0$ and to $[e_0+e_5]$ otherwise. Indeed, if $u'\ne0$, take the columns of $g^{-1}$ to be $u$, a vector whose dot product with $u'$ is one, and a vector in $(u')^\perp$ independent of $u$, scaled to give determinant one. In this case the involution sends $[e_0+e_5]$ to $[e_5]$, which can be sent to $[e_0]$ by interchanging the two triples and permuting coordinates. By~\eqref{eq:hex-lines} and $Q_0=0$, every original line through $[e_0]$ has the form $\langle e_0,ae_5+be_6\rangle$. Taking $g=\operatorname{diag}(1,g')$ for a suitable $g'\in\mathrm{SL}_2(\mathbb F_q)$ sends this line to $\langle e_0,e_6\rangle$.
\end{proof}

\begin{proof}[Proof of Proposition~\ref{prop:four-lines}]
Let $\mathcal A\subseteq\mathbb F_q^{14}$ consist of all ordered bases $(v,w)$ of the two-dimensional subspaces representing the points $x$ in the proposition. We apply Lemma~\ref{lem:quad} with $m=14$ and $r=9$. Five of the nine polynomials come from the equations for a line of the hexagon and the other four from the conditions $d(x,z_i)=4$.

Fix $(v,w)\in\mathcal A$ representing $x$. By Lemma~\ref{lem:coordinates} and a change of basis in $\mathrm{GL}_2(\mathbb F_q)$, we may assume that $(v,w)=(e_0,e_6)$. Indeed, we apply the same linear map of $\mathbb F_q^7$ to all the lines, including those representing $z_1,\ldots,z_4$, and the same change of basis to every pair in $\mathcal A$. This gives an invertible linear transformation of $\mathbb F_q^{14}$. Composing the polynomials in the new coordinates with this transformation gives polynomials vanishing on the original $\mathcal A$ and preserves the rank of their differentials.

The first five polynomials are $Q_0(v)$, $Q_0(w)$, $\beta(v,w)$, $p_{01}-p_{36}$ and $p_{03}-p_{56}$. At $(e_0,e_6)$ a variation $(v',w')$ lies in the common kernel of their differentials if and only if
\begin{equation*}
v'_4=w'_2=0,\qquad w'_4=v'_2,\qquad w'_1=v'_3,\qquad w'_3=v'_5.
\end{equation*}
These five conditions are independent. For each $i$, let $Z_i$ be a nonzero Pl\"ucker representative of $z_i$. The remaining four polynomials are $P_i(v,w)=\Phi(v\wedge w,Z_i)$. They vanish on $\mathcal A$ since $d(x,z_i)=4$ for every $x$ under consideration.

To check independence modulo the first five differentials, we restrict to variations supported on coordinates $1,3,5$. The above conditions then give
\begin{equation}\label{eq:variations}
v'=t_0e_1+t_1e_3+t_2e_5,\qquad w'=t_1e_1+t_2e_3+t_3e_5.
\end{equation}
\Needspace{7\baselineskip}
Fix $i$ and write $Z_i=r\wedge s$. The matrix of pairings between $(e_0,e_6)$ and $(r,s)$ is $\left(\begin{smallmatrix}r_4&s_4\\r_2&s_2\end{smallmatrix}\right)$. Its left kernel has dimension one, since the unique point of $\langle e_0,e_6\rangle$ perpendicular to $\langle r,s\rangle$ represents $\ell_x(z_i)$. We may therefore choose $r,s$ so that $(r_4,r_2)=(A,B)\ne(0,0)$ and $s_4=s_2=0$, scaling $Z_i$ if necessary. Then $\ell_x(z_i)$ is represented by $[Be_0+Ae_6]$.

Applying $p_{12}=p_{34}$ and $p_{23}=p_{45}$ to $r,s$ gives $Bs_1=As_3$ and $As_5=Bs_3$. Thus $(s_1,s_3,s_5)=c(A^2,AB,B^2)$ for some $c\in\mathbb F_q$. We have $c\ne0$, since otherwise $s\in\langle e_0,e_6\rangle$, whereas the original lines representing $x$ and $z_i$ are disjoint. Expanding the determinant defining $P_i$ to first order in the directions~\eqref{eq:variations} gives
\begin{align*}
dP_i(v',w')&=B\beta(v',s)+A\beta(w',s)\\
&=B(t_0s_5+t_2s_1)+A(t_1s_5+t_3s_1)\\
&=c(B^3t_0+AB^2t_1+A^2Bt_2+A^3t_3).
\end{align*}
Restoring the indices, the four coefficient vectors are $c_i(B_i^3,A_iB_i^2,A_i^2B_i,A_i^3)$. By the Vandermonde identity, their determinant is $\big(\prod_i c_i\big)\prod_{i<j}(B_iA_j-A_iB_j)$. This is nonzero since the four lines $\ell_x(z_i)$ are distinct. Thus the last four differentials are linearly independent on the common kernel of the first five. Lemma~\ref{lem:quad} gives $|\mathcal A|=O(q^5)$. Since each point contributes $(q^2-1)(q^2-q)$ ordered bases, there are $O(q)$ such points.
\end{proof}

\section{Random cuts in the dual split Cayley hexagon}\label{sec:cuts}

Recall that $n=|V|=(q+1)(q^4+q^2+1)$. Let $J=\Gamma_2\cup\Gamma_4$ be the graph on $V$ in which two distinct points are adjacent if they are nonopposite. For a graph $H$ on $V$, let $e_H(S)$ be the number of edges induced by $S\subseteq V$, and let $e_H(A,B)$ be the number of edges between two disjoint sets $A,B\subseteq V$.

Each edge $xy$ of $\Gamma_4$ has a unique \emph{center}, namely the midpoint $z$ of the shortest path from $x$ to $y$ in the incidence graph. We use the following variant of the idea in~\cite[Remark~2.4]{HIM}.

Fix a labeling of each line $\ell$ by $\mathbb Z/(q+1)\mathbb Z$. For every $z\in\ell$, the pairs $(z+i,z-i)$, $1\le i\le q/2$, partition $\ell\setminus\{z\}$ since $q+1$ is odd. Here addition and subtraction refer to the fixed labeling of $\ell$. Independently for each $(z,\ell,i)$, assign the two points the real signs $+1$ and $-1$ in a uniformly random order. For $d(x,z)=2$, let $\xi_{xz}$ denote the sign assigned to $x$ at $z$. Let $G$ be the spanning subgraph of $\Gamma_4$ in which an edge $xy$ with center $z$ is retained if and only if $\xi_{xz}\ne\xi_{yz}$.

The graph $G$ is regular of degree $d_G=q^3(q+1)/2$. Indeed, for each point $x$ there are $q(q+1)$ possible centers $z$. For each such $z$, every line through $z$ other than the line through $x,z$ contributes exactly $q/2$ neighbors of $x$. All these neighbors are distinct by the uniqueness of shortest paths of length four.

A \emph{Kantor configuration} consists of four points pairwise at distance four for which the six pairs have distinct centers. Since $q\equiv2\pmod 3$, the dual split Cayley hexagon contains no Kantor configuration~\cite[Proposition~4.1]{HIM}. In any copy of $K_4$ in $\Gamma_4$, two edges therefore have the same center $z$. Choose three distinct endpoints of these edges. They lie on distinct lines through $z$ since their pairwise distances are four. All three pairs thus have center $z$. Two of the three points receive the same sign at $z$, so $G$ is $K_4$-free.

We use the following two properties of $G$ in Section~\ref{sec:count}.

\Needspace{13\baselineskip}
\begin{proposition}\label{prop:cuts}
For every fixed $\tau>0$ there exists $\eta>0$ such that, with probability tending to one as $q\to\infty$, the following hold simultaneously.
\begin{enumerate}
\item[(i)] All nonprincipal eigenvalues of $G$ have absolute value at most $4.6q^2$. For every nonempty $S\subseteq V$ of size $s$, the number of vertices with fewer than $s/(32q)$ neighbors in $S$ is less than $100q^6/s$.
\item[(ii)] Let $R\subseteq V$ have size $r$ with $q^{2.99}\le r\le 10q^3$. If $\Delta(G[R])\le\eta r/q$, then either $|R\cap D(\ell)|\ge r/2$ for some line $\ell$, or there is a set $S\subseteq R$ of size $s\ge r/3$ such that $\max_{z\in V}|S\cap B(z)|\le q^{1.8}$ and $e_J(S)\le\tau s^2/q$.
\end{enumerate}
\end{proposition}

\subsection{A spectral bound}

\begin{proof}[Proof of Proposition~\ref{prop:cuts}\textup{(i)}]
Set $\xi_{xz}=0$ when $d(x,z)\ne2$ and put $M=(\xi_{xz})_{x,z\in V}$. To distinguish the lines through each center $z$, let $N$ have rows indexed by $x\in V$ and columns indexed by incident pairs $(z,\ell)$, with $N_{x,(z,\ell)}=\xi_{xz}\mathbf 1_{\{x\in\ell\}}$. The adjacency matrix $A_G$ of $G$ satisfies
\begin{equation}\label{eq:gram}
2A_G=A_4-MM^{\mathrm T}+NN^{\mathrm T}.
\end{equation}
Indeed, $(MM^{\mathrm T})_{xy}$ is the sum of $\xi_{xz}\xi_{yz}$ over the common neighbors $z$ of $x,y$ in $\Gamma_2$. The corresponding entry of $NN^{\mathrm T}$ sums precisely those terms for which $x,y$ lie on the same line through $z$. The diagonal terms cancel, as do all terms for distinct collinear points by the girth condition. Opposite points have no common neighbor in $\Gamma_2$. If $d(x,y)=4$, the unique common neighbor is the center $z$ of $xy$, so the right-hand side has entry $1-\xi_{xz}\xi_{yz}$.

Write $M=M_++M_-$ and $N=N_++N_-$ according to the position of $x$ in the pair $(z+i,z-i)$, regardless of the sign it receives. Each random choice contributes exactly one entry to each of the four matrices. Thus the nonzero entries within each matrix are independent uniform signs. On each line through $x$, the centers for which $x$ is in the first position are $x-i$, $1\le i\le q/2$, and similarly for the second position. Thus each row of each matrix has $\Delta=q(q+1)/2$ nonzero entries. Each column of $M_\pm$ has $\Delta$ nonzero entries and each column of $N_\pm$ has $q/2$.

Write $\|\cdot\|$ for the operator norm. For any one of these $a\times b$ matrices $B$, apply the bound of Bandeira and van Handel~\cite[Corollary~3.12]{BvH} to the symmetric matrix $\bigl(\begin{smallmatrix}0&B\\B^{\mathrm T}&0\end{smallmatrix}\bigr)$. Its norm is $\|B\|$. The entries above the diagonal are independent, symmetric and bounded in absolute value by one. The variances in each row sum to at most $\Delta$. Taking $\varepsilon=0.01$ and $t=\sqrt q$ in their bound gives
\begin{equation*}
\Pr\big(\|B\|\ge 2.02\sqrt\Delta+\sqrt q\big)\le(a+b)e^{-cq}
\end{equation*}
for an absolute constant $c>0$. Since $a+b\le n(q+2)$, a union bound over the four matrices and the triangle inequality give $\max\{\|M\|,\|N\|\}\le4.04\sqrt\Delta+2\sqrt q$ with probability tending to one. On this event, by~\eqref{eq:gram} and the eigenvalue bound for $A_4$, every unit vector $v\perp\mathbf 1$ satisfies
\begin{align*}
2|v^{\mathrm T}A_Gv|&\le q(q+1)+\big|\|N^{\mathrm T}v\|^2-\|M^{\mathrm T}v\|^2\big|\\
&\le q(q+1)+\max\{\|M\|^2,\|N\|^2\}\le (9.1608+o(1))q^2.
\end{align*}
Thus all nonprincipal eigenvalues of $G$ have absolute value at most $4.6q^2$ for sufficiently large $q$.

Let $S\subseteq V$ have size $s>0$ and let $T$ consist of the vertices with fewer than $s/(32q)$ neighbors in $S$. If $s|T|\ge100q^6$, the expander mixing lemma gives
\begin{equation*}
\frac{\mathbf 1_T^{\mathrm T}A_G\mathbf 1_S}{s|T|}\ge\frac{d_G}{n}-\frac{4.6q^2}{\sqrt{s|T|}}\ge\frac{1/2-0.46+o(1)}{q}>\frac{1}{32q},
\end{equation*}
contrary to the definition of $T$.
\end{proof}

\subsection{Sets with few edges after the cuts}

To prove Proposition~\ref{prop:cuts}\textup{(ii)}, we first control the number of edges between large subsets of two balls whose centers are noncollinear.

\begin{lemma}\label{lem:cross-balls}
With probability tending to one, for every $z,y\in V$ with $d(z,y)\in\{4,6\}$ and all disjoint sets $A\subseteq B(z)$, $B\subseteq B(y)$ with $|A|,|B|\ge q^{1.8}$, we have $e_G(A,B)\ge |A||B|/(8q)$.
\end{lemma}
\begin{proof}
We work in the original split Cayley hexagon. The points $z,y$ of the dual correspond to lines $Z,Y$ of the original hexagon, and $B(z)$ consists of $Z$ and the lines meeting $Z$, with a similar description for $B(y)$. We first find at least $|A||B|/(2q)$ pairs in $A\times B$ at distance four with distinct centers. To this end, we show that after omitting $O(q)$ lines from each ball, pairs at distance four correspond to incidences between points and lines in the affine plane over $\mathbb F_q$.

Recall from Section~\ref{sec:geom} that two lines are nonopposite if and only if the $2\times2$ matrix of pairings under $\beta$ between their bases is singular.

An \emph{apartment} is a cycle of length $12$ in the incidence graph. Every shortest path lies in an apartment. Indeed, extend it without backtracking to a path of length six, which is a shortest path by the girth condition. Any other neighbor of the first vertex is at distance at least five from the last vertex by the triangle inequality and at most five by bipartiteness and the diameter bound. The resulting two shortest paths form an apartment by the girth condition. Order the cycle starting at $Z$ and following a shortest path to $Y$. By transitivity on ordered apartments~\cite[Section~1.4.3]{Offer}, it suffices to consider one ordered pair $(Z,Y)$ at each distance. We use automorphisms only for this geometric assertion, since they need not preserve the fixed labelings of the lines.

Take $Z=\langle e_0,e_5\rangle$. The $q^2$ lines
\begin{equation*}
P(a,t)=\langle e_0+a e_5,\ a^2e_2+a e_3+t e_5+e_6\rangle,\qquad a,t\in\mathbb F_q,
\end{equation*}
belong to $B(z)$. Indeed, the two generators satisfy $Q_0=0$, are perpendicular and satisfy~\eqref{eq:hex-lines}. The intersection of $P(a,t)$ with $Z$ determines $a$, and the second generator, normalized to have $e_6$-coordinate one and $e_0$-coordinate zero, determines $t$. Thus the lines are distinct and account for all but $q+1$ elements of $B(z)$. The same verification applies to the $q^2$ lines $Q(b,s)$ in $B(y)$ in each case below.

If $d(z,y)=6$, take $Y=\langle e_4,e_1\rangle$ and $Q(b,s)=\langle e_4+b e_1,\ b^2e_6+b e_3+s e_1+e_2\rangle$. The matrix of pairings for $(Z,Y)$ is the identity, while for $(P(a,t),Q(b,s))$ its determinant is
\begin{equation*}
\det\begin{pmatrix}1+ab&as\\bt&1+a^2b^2+ts\end{pmatrix}=(1+ab)^3+ts.
\end{equation*}
Cubing permutes $\mathbb F_q$ since $q\equiv2\pmod3$. For $t,s\ne0$, vanishing of the determinant is equivalent to incidence between the point $(a,t^{1/3})$ and the line $bX_1+s^{1/3}X_2=1$. The determinants for $(P,Y)$ and $(Z,Q)$ are $t$ and $s$, respectively.

If $d(z,y)=4$, take $Y=\langle e_1,e_6\rangle$ and $Q(b,s)=\langle e_1+b e_6,\ b^2e_0+b e_3+s e_6+e_4\rangle$. The two lines $Z,Y$ are disjoint and their matrix of pairings is singular, so their distance is four. For $(P(a,t),Q(b,s))$ the determinant is
\begin{equation*}
\det\begin{pmatrix}a&1\\a^2b+t&a^2s\end{pmatrix}=a^3s+a^2b+t.
\end{equation*}
For $a\ne0$ it vanishes exactly when $(a,t/a^2)$ lies on the line $X_2=sX_1+b$. The determinants for $(P,Y)$ and $(Z,Q)$ are $a^3$ and $1$, respectively.

In either case the resulting affine points are distinct, as are the affine lines. The parameter exclusions cost only $O(q)$ elements of each ball. Every remaining $P$ is opposite $Y$, and every remaining $Q$ is opposite $Z$. In particular, $P$ cannot meet $Q$, since $Q$ meets $Y$. Thus nonopposition between $P$ and $Q$ is equivalent to distance four.

Let $a',b'$ denote the numbers of affine points and lines obtained from $A,B$, respectively. For each affine line $\ell$, write $n_\ell$ for the number of the $a'$ points on $\ell$. Counting incidences and pairs of points gives $\sum_\ell n_\ell=(q+1)a'$ and $\sum_\ell n_\ell(n_\ell-1)=a'(a'-1)$, where the sums range over all $q(q+1)$ affine lines. Hence $\sum_\ell(n_\ell-a'/q)^2\le qa'$. By Cauchy--Schwarz the number of incidences with the chosen $b'$ lines is at least $a'b'/q-\sqrt{qa'b'}\ge |A||B|/(2q)$ for large $q$, since $a'=|A|-O(q)$, $b'=|B|-O(q)$ and $|A||B|\ge q^{3.6}$.

These pairs have distinct centers. In fact, in the dual hexagon a center belonging to $B(z)$ would put the point corresponding to $Q$ at distance at most four from $z$, a contradiction. Likewise it cannot belong to $B(y)$. A point outside $B(z)$ is at distance two from at most one point of $B(z)$, by uniqueness of shortest paths of length four. The same holds for $B(y)$, so the center determines both endpoints.

Apply the inverse automorphism to these pairs. Their distances and the distinctness of their centers are preserved. For each pair the two signs are independent since the endpoints lie on different lines through the center. Distinct centers use disjoint random choices, so the corresponding edges are retained independently with probability $1/2$. By the Chernoff bound, the probability of fewer than $|A||B|/(8q)$ surviving edges is at most $\exp(-\Omega(q^{2.6}))$. The number of choices of $z,y,A,B$ is at most $n^2 2^{2(q^2+q+1)}=\exp(O(q^2))$, so the union bound proves the lemma.
\end{proof}

\begin{proof}[Proof of Proposition~\ref{prop:cuts}\textup{(ii)}]
Take $\eta=\min\{1,\tau\}/100$. We first show that with probability tending to one every $S\subseteq V$ of size $q^{2.99}/3\le s\le10q^3$ satisfying $\max_z|S\cap B(z)|\le q^{1.8}$ and $e_{\Gamma_4}(S)\ge\tau s^2/(2q)$ also satisfies $e_G(S)\ge\tau s^2/(8q)$. Fix such an $S$ and put $m=e_{\Gamma_4}(S)$ and $X=e_G(S)$. For each edge of $\Gamma_4[S]$, the two signs at its center are independent. Thus $\mathbb E X=m/2$. Let $b_j$ count the edges of $\Gamma_4[S]$ affected by changing the $j$th random choice. This changes $X$ by at most $b_j$. Since only two signs at a single center $z$ are flipped, $b_j\le2|S\cap B(z)|\le2q^{1.8}$. Each edge uses two choices, so $\sum_j b_j=2m$ and $\sum_j b_j^2\le4mq^{1.8}$. The bounded differences inequality gives
\begin{equation*}
\Pr(X<m/4)\le\exp\left(-\frac{2(m/4)^2}{\sum_j b_j^2}\right)\le\exp\left(-\frac{m}{32q^{1.8}}\right)\le\exp\left(-\frac{\tau s^2}{64q^{2.8}}\right).
\end{equation*}
Since $s/q^{2.8}\ge q^{0.19}/3$, this bound remains $o(1)$ after summing over the at most $n^s$ choices for each $s$ and all admissible sizes. Moreover, by the eigenvalue bound for $A_2$, $e_{\Gamma_2}(S)=O(s^2/q^3+qs)=o(s^2/q)$ throughout this range.

Assume this event and the conclusion of Lemma~\ref{lem:cross-balls} both hold. Starting with $R$, repeatedly remove the intersection of the remaining set with a ball whenever that intersection has size at least $q^{1.8}$. If the remaining set $S$ at termination has size $s\ge r/3$, then $e_G(S)\le e_G(R)\le \eta r^2/(2q)<\tau s^2/(8q)$. Hence $e_{\Gamma_4}(S)<\tau s^2/(2q)$, and adding $e_{\Gamma_2}(S)$ proves the second alternative.

Otherwise, let $C$ be the set of centers used in the removal procedure, and for $z\in C$ write $R_z$ for the set removed from $B(z)$. The sets $R_z$ are disjoint and $\sum_{z\in C}|R_z|>2r/3$. For each $z\in C$, Lemma~\ref{lem:cross-balls} and the maximum degree bound give
\begin{equation*}
\frac{|R_z|}{8q}\sum_{y\in C\setminus B(z)}|R_y|\le e_G(R_z,R\setminus R_z)\le\frac{\eta r}{q}|R_z|.
\end{equation*}
Thus $\sum_{y\in C\setminus B(z)}|R_y|\le8\eta r$. Fix $z\in C$. Since $\sum_{y\in C\cap B(z)}|R_y|>(2/3-8\eta)r$ and $|R_z|\le q^2+q+1=o(r)$, we can choose $y\in C\cap B(z)$ distinct from $z$. By the girth condition, $B(z)\cap B(y)$ is the line $\ell$ through $z,y$. Applying the preceding bound to both $z$ and $y$ gives $\sum_{w\in C\cap\ell}|R_w|>(2/3-16\eta)r>r/2$. As $R_w\subseteq D(\ell)$ for every $w\in C\cap\ell$, this proves the first alternative.
\end{proof}

\section{Intersections of hyperplane sections}\label{sec:over}

Throughout Sections~\ref{sec:over}--\ref{sec:count}, we assume that $q=2^{2h+1}$ is sufficiently large. Put $u=10^{-6}$ and $L=\log q$. In this section let $S\subseteq V$ have size $s$ with $q^{3-u}\le s\le10q^3$, and suppose that $|S\cap B(c)|\le q^{1.8}$ for every $c\in V$. For $y,z\in V$, write
\begin{equation*}
M_y=S\cap H_y,\qquad \lambda_y=\frac{q|M_y|}{s},\qquad \theta_{yz}=\frac{q|M_y\cap M_z|}{s}.
\end{equation*}
In $q$ independent uniform draws from $S$, the expected numbers of draws in $H_y$ and in $H_y\cap H_z$ are $\lambda_y$ and $\theta_{yz}$, respectively. In Section~\ref{sec:samples} we will need to bound, for a fixed $y$, the number of points $z$ for which $\theta_{yz}$ is large.

We first record two consequences of the spectra of $\Gamma_2$ and $\Gamma_4$. The matrix $A=I+A_2+A_4$ has entries $A_{xy}=\mathbf 1_{\{x\in H_y\}}$ and row sum $1+q+\cdots+q^4$. Put $p=(1+q+\cdots+q^4)/n$, so that $1-pq=1/n$. By the triangle inequality and the eigenvalue bounds for $A_2$ and $A_4$, the operator norm of $A$ on $\mathbf 1^\perp$ is at most $2q^2$ for sufficiently large $q$. Applying $A$ to $\mathbf 1_U-(|U|/n)\mathbf 1$ gives, for every $U\subseteq V$,
\begin{equation}\label{eq:mix}
\sum_{x\in V}\big(|H_x\cap U|-p|U|\big)^2\le 4q^4|U|.
\end{equation}
In particular, since $\sum_{y\in V}(\lambda_y-pq)=0$, taking $U=S$ in~\eqref{eq:mix} gives
\begin{equation}\label{eq:lambda}
\sum_{y\in V}(\lambda_y-1)^2=\sum_{y\in V}(\lambda_y-pq)^2+n(1-pq)^2\le\frac{4q^6}{s}+\frac1n.
\end{equation}

\Needspace{8\baselineskip}
\begin{lemma}\label{lem:over}
There is a set $E\subseteq V$ of size at most $q^{3.01}$ such that the following hold for every $y\in V$ and every $q^{-10u}\le a\le2$.
\begin{enumerate}
\item[(i)] If $\lambda_y\le L^2$, then at most $q^{1.1}$ points $z\in V$ satisfy $\theta_{yz}\ge a$.
\item[(ii)] If $\lambda_y\le2$, then at most $24/a$ points $z\in V\setminus E$ satisfy $\theta_{yz}\ge a$.
\end{enumerate}
\end{lemma}

For fixed $y,a$, we define an auxiliary graph on the points $z$ with $\theta_{yz}\ge a$. Both endpoints of every edge will lie in $E$. We use the girth of the hexagon to bound the maximum degree and Proposition~\ref{prop:four-lines} to bound the independence number.

\begin{proof}
Put $\delta=100u$ and $T=q^{2-\delta}$. Let $\mathcal L$ be the set of lines containing at least $T/(4q)$ points of $S$. Let $E_1$ be the union of all lines $\ell$ with $|S\cap D(\ell)|\ge T$, and let $E_2$ consist of the points at distance at most three from at least $T/(4q)$ lines of $\mathcal L$. We take $E=E_1\cup E_2$.

We first bound $|E|$. Each pair of distinct collinear points lies on a unique line, so the eigenvalue bound for $A_2$ gives
\begin{equation*}
\sum_\ell |S\cap\ell|(|S\cap\ell|-1)=\mathbf 1_S^{\mathrm T}A_2\mathbf 1_S\le q(q+1)s^2/n+2qs=O(q^4).
\end{equation*}
It follows that $|\mathcal L|=O(q^{2+2\delta})$. Let $N$ be the point-line incidence matrix. Then $NN^{\mathrm T}=(q+1)I+A_2$. The $(x,\ell)$-entry of $A_2N$ is $q$, $1$ or $0$ according as $d(x,\ell)$ is $1$, $3$ or $5$. Thus the matrix $M=(A_2-(q-1)I)N$ has entries $\mathbf 1_{\{x\in D(\ell)\}}$. Its row and column sums are $(q+1)(1+q^2)$. Since $N$ has operator norm $O(q^{1/2})$ on $\mathbf 1^\perp$, the corresponding norm of $M$ is $O(q^{3/2})$.

As in~\eqref{eq:mix}, the entries of $M^{\mathrm T}\mathbf 1_S$ have mean $(q+1)(1+q^2)s/n=O(q)$ and sum of squared deviations $O(q^3s)$. Hence at most $O(q^3s/T^2)=O(q^{2+2\delta})$ lines contribute to $E_1$, giving $|E_1|=O(q^{3+2\delta})$. Similarly, the entries of $M\mathbf 1_{\mathcal L}$ have mean $O(q^{2\delta})=o(T/q)$ and sum of squared deviations $O(q^3|\mathcal L|)$. Thus $|E_2|=O(q^3|\mathcal L|/(T/q)^2)=O(q^{3+4\delta})$, and so $|E|\le q^{3.01}$ for sufficiently large $q$.

Fix a point $y$ with $\lambda_y\le L^2$ and a number $a$ with $q^{-10u}\le a\le2$. Put $m=|M_y|$ and $Z=\{z\in V:\theta_{yz}\ge a\}$. We may assume $Z\ne\varnothing$, so $\lambda_y\ge a>0$. For distinct $z,z'\in Z$, call $x\in M_y$ a \emph{witness} for $z,z'$ if $d(x,z)=d(x,z')=4$ and $\ell_x(z)=\ell_x(z')$. In the auxiliary graph on $Z$, join $z$ and $z'$ if they have at least $T$ witnesses.

We claim that both endpoints of every edge belong to $E$. Let $z,z'$ be adjacent and let $x$ be a witness. The common first line $\ell$ contains $x$ and has distance three from both $z$ and $z'$. If $d(z,z')\le4$, the three shortest paths between $z,z'$ and $\ell$ have total length at most ten, so their union is a tree by the girth condition. Since $\ell$ is equidistant from $z$ and $z'$, the two paths from $\ell$ to $z$ and $z'$ diverge at the midpoint of the path from $z$ to $z'$. If $d(z,z')=2$, this midpoint is the line $\ell_0$ joining $z,z'$ and $d(\ell,\ell_0)=2$. Thus all witnesses belong to $S\cap D(\ell_0)$, giving $z,z'\in E_1$. If $d(z,z')=4$, the midpoint is a point $c$ on $\ell$. All witnesses then belong to $S\cap B(c)$, which is impossible since $q^{1.8}<T$.

If $d(z,z')=6$, then $\ell$ is the middle line of a shortest path from $z$ to $z'$. There are $q+1$ such paths, since every line through $z$ is at distance five from $z'$ and the remaining path is unique. Their middle lines are distinct by uniqueness of paths of length three. If fewer than $T/(4q)$ middle lines belong to $\mathcal L$, those in $\mathcal L$ contain fewer than $(q+1)T/(4q)$ points of $S$ in total, and the same bound holds for the others by definition. This gives fewer than $T$ witnesses, a contradiction. Thus $z,z'\in E_2$, proving the claim.

We next bound the maximum degree $\Delta$ of the auxiliary graph. Fix a vertex $z$ of degree $\Delta$ and count triples $(z',x,x')$ where $z'$ is a neighbor of $z$ and $x,x'$ are witnesses for $z,z'$, possibly equal. There are at least $\Delta T^2$ such triples. For fixed $x,x'$, the lines $\ell=\ell_x(z)$ and $\ell'=\ell_{x'}(z)$ are determined independently of $z'$.

Suppose first that $\ell,\ell'$ coincide or meet. Let $c$ be the point of $\ell$ nearest to $z$. If the lines are distinct, the three shortest paths between $z,\ell,\ell'$ have lengths $3,3,2$ and form a tree, so the two lines meet at $c$. In either case $x'\in S\cap B(c)$, giving at most $q^{1.8}$ choices for $x'$ for each $z',x$.

If $\ell,\ell'$ are disjoint, there are at most $q+1$ choices for $z'$ for each $x,x'$. Indeed, $z'$ has distance three from both lines. If $d(\ell,\ell')=4$, the same tree argument puts $z'$ on the middle line of their shortest path. If $d(\ell,\ell')=6$, then $z'$ is the midpoint of one of the $q+1$ shortest paths between them. Consequently $\Delta T^2\le\Delta m q^{1.8}+m^2(q+1)$. Since $m\le10q^2L^2$, we have $mq^{1.8}=o(T^2)$ and hence $\Delta=O(q^{1+2\delta}L^4)$.

Finally, let $Z'\subseteq Z$ be an independent set of size $t$ in the auxiliary graph. For $x\in M_y$, let $d_x$ be the number of points of $Z'$ at distance four from $x$. Each $z\in Z'$ has at least $as/q$ points of $M_y$ in $H_z$, of which at most $q^{1.8}$ lie in $B(z)$. As $as/q\ge q^{2-11u}$, we obtain $\sum_{x\in M_y}d_x\ge tas/(2q)$.

Fix four distinct points of $Z'$. By Proposition~\ref{prop:four-lines}, only $O(q)$ points $x\in M_y$ are at distance four from each of them with the four shortest paths beginning on distinct lines. Every other $x\in M_y$ at distance four from all four points is a witness for one of the six pairs. Each pair has fewer than $T$ witnesses by independence. Write $w_+=\max\{w,0\}$. Since $(d-3)_+^4\le4!\binom d4$ for every nonnegative integer $d$, Jensen's inequality and double counting give
\begin{equation*}
m\left(\frac{ta}{2\lambda_y}-3\right)_+^4\le\sum_{x\in M_y}(d_x-3)_+^4\le 4!\sum_{x\in M_y}\binom{d_x}{4}\le t^4\big(O(q)+6T\big).
\end{equation*}
If $t\ge12\lambda_y/a$, then $ta/(2\lambda_y)-3\ge ta/(4\lambda_y)$, giving $m(a/\lambda_y)^4=O(T)$. This is impossible since
\begin{equation*}
\frac{m}{T}\left(\frac a{\lambda_y}\right)^4=\frac{sa^4}{qT\lambda_y^3}\ge\frac{q^{\delta-41u}}{L^6}=\frac{q^{59u}}{L^6}\longrightarrow\infty.
\end{equation*}
Thus every independent set has size less than $12\lambda_y/a$. A greedy coloring with at most $\Delta+1$ colors gives $|Z|\le(\Delta+1)12L^2/a=O(q^{1+210u}L^6)\le q^{1.1}$. Moreover, $Z\setminus E$ is independent, so $|Z\setminus E|\le24/a$ whenever $\lambda_y\le2$.
\end{proof}

\Needspace{11\baselineskip}
\section{Covering most of a sparse set}\label{sec:samples}

For $s>0$, put $b(s)=\max\{0,\log(q^3/s)\}$. The following proposition will be applied to the set $S$ in Proposition~\ref{prop:cuts}\textup{(ii)}. When $s=\Theta(q^3)$, it gives a family of $\exp(O(q\log q))$ sets of size $O(q^3)$ such that each admissible $S$ has at least $90\%$ of its points in some member of the family.

\begin{proposition}\label{prop:describe}
There are absolute constants $\tau,C>0$ such that for every integer $q^{3-u}\le s\le10q^3$ there is a family $\mathcal W_s$ of at most $\exp(CqL(b(s)+1))$ subsets of $V$, each of size at most $q^3\exp(C(b(s)+1))$, with the following property. If $S\subseteq V$ has size $s$, $\max_{c\in V}|S\cap B(c)|\le q^{1.8}$ and
\begin{equation}\label{eq:sparse}
\sum_{y\in S}|S\cap H_y|\le 3\tau s^2/q,
\end{equation}
then $|S\cap W|\ge0.9s$ for some $W\in\mathcal W_s$.
\end{proposition}

Fix $S$ as in Proposition~\ref{prop:describe}, retain the notation of Section~\ref{sec:over} and write $b=b(s)$. By~\eqref{eq:sparse}, the average of $\lambda_y$ over $y\in S$ is at most $3\tau$, while by~\eqref{eq:lambda}, $\lambda_y$ is close to one for most $y\in V$. Thus a sample from $S$ is more likely to miss $H_y$ when $y$ is a typical point of $S$ than when it is a typical point of $V$.

Following~\cite{OAI}, we subtract from each indicator the probability of missing $H_y$ when $\lambda_y=1$. As in~\cite{Davis}, we successively restrict the set of indices $y$. We first choose $W_0$ containing most of $S$. Given $W_i$, we use fresh samples from $S$ to estimate, for each $x\in W_0$, how many points $y\in H_x\cap W_i$ have small $\lambda_y$. We put $x$ in $W_{i+1}$ if the estimate is small. The variance bound depends on $|H_x\cap W_i|$, which is why we restrict $y$ to $W_i$. Testing all $x\in W_0$ keeps the errors from accumulating. In total, $O(q(b+1))$ draws suffice to specify the final set.

\subsection{A variance estimate}

Fix an even integer $r_0>100/u$. For $0<\rho\le1$, take $r_0$ independent samples from $S$. In each sample first choose a Poisson random variable with mean $\rho q$, and then make that many independent uniform draws from $S$ with replacement. Let $I_{yj}$ be the indicator that the $j$th sample contains no point of $H_y$. Put
\begin{equation*}
Y_y=\prod_{j=1}^{r_0}\frac{I_{yj}-e^{-\rho}}{1-e^{-\rho}},\qquad h_\rho(v)=\left(\frac{e^{-\rho v}-e^{-\rho}}{1-e^{-\rho}}\right)^{r_0}.
\end{equation*}
The number of draws in $H_y$ in one sample is Poisson with mean $\rho q|M_y|/s=\rho\lambda_y$. Thus $\mathbb E I_{yj}=e^{-\rho\lambda_y}$ and $\mathbb E Y_y=h_\rho(\lambda_y)\ge0$, since $r_0$ is even. In particular, $h_\rho(0)=1$ and $h_\rho(1)=0$. The product over independent samples gives the power $\theta_{yz}^{r_0}$ in the covariance bound~\eqref{eq:cov} below. For a fixed $W\subseteq V$ and $x\in V$, let $T_x=\sum_{y\in H_x\cap W}Y_y$. Given $W$, $\rho$ and the samples, we can compute $T_x$ without knowing $S$.

\begin{lemma}\label{lem:variance}
For all but $o(s)$ points $x\in V$, the following holds for every $0<\rho\le1$ and every fixed $W\subseteq V$ with $\lambda_y\le L^2$ for all $y\in W$.
\begin{equation*}
\operatorname{Var}(T_x)\le C_0\rho^{-2r_0}\big(|H_x\cap W|+q^{4-2u}\big),
\end{equation*}
where $C_0$ is an absolute constant.
\end{lemma}

\begin{proof}
Write $g_y=(e^{-\rho\lambda_y}-e^{-\rho})/(1-e^{-\rho})$. Since $1-e^{-\rho}\ge\rho/2$, the mean value theorem gives $|g_y|\le2|\lambda_y-1|$. For one sample the probability of missing $H_y\cup H_z$ is $e^{-\rho(\lambda_y+\lambda_z-\theta_{yz})}$. Hence the covariance of the two factors in $Y_y,Y_z$ corresponding to this sample is
\begin{equation*}
c_{yz}=\frac{e^{-\rho(\lambda_y+\lambda_z-\theta_{yz})}(1-e^{-\rho\theta_{yz}})}{(1-e^{-\rho})^2}\le\frac{4\theta_{yz}}{\rho}.
\end{equation*}
Independence of the $r_0$ samples gives $\operatorname{Cov}(Y_y,Y_z)=(g_yg_z+c_{yz})^{r_0}-(g_yg_z)^{r_0}$. Both bases have absolute value at most $4/\rho^2$, since each normalized indicator has absolute value at most $2/\rho$. Factoring the difference of powers and also bounding the two powers separately gives
\begin{equation}\label{eq:general-cov}
|\operatorname{Cov}(Y_y,Y_z)|\le C\rho^{-2r_0}\min\{1,\theta_{yz}\}.
\end{equation}
If $|\lambda_y-1|,|\lambda_z-1|\le q^{-u}$, then $|g_yg_z|\le4q^{-2u}$, so we also have
\begin{equation}\label{eq:cov}
|\operatorname{Cov}(Y_y,Y_z)|\le C\rho^{-2r_0}\big(q^{-2ur_0}+\theta_{yz}^{r_0}\big).
\end{equation}
Here and below $C$ denotes an absolute constant whose value may change from line to line.

Let $E$ be given by Lemma~\ref{lem:over} and put $P_0=\{y\in V:|\lambda_y-1|>q^{-u}\}$. We split the sum defining $T_x$ according to whether $y$ belongs to $P_0$, $E\setminus P_0$ or $V\setminus(P_0\cup E)$.

By~\eqref{eq:lambda}, $|P_0|=O(q^{6+2u}/s)=O(q^{3+3u})$. Since $p|P_0|=O(q^{2+3u})$, it follows from~\eqref{eq:mix} that the number of $x$ with $|H_x\cap P_0|>q^{2+4u}$ is $O(q^4|P_0|/q^{4+8u})=O(q^{3-5u})=o(s)$. For each remaining $x$ and each $y\in H_x\cap W\cap P_0$, Lemma~\ref{lem:over}\textup{(i)} gives at most $q^{1.1}$ choices of $z$ with $\theta_{yz}\ge q^{-10u}$. Summing~\eqref{eq:general-cov} over ordered pairs in this first class bounds the variance of its sum by
\begin{equation*}
C\rho^{-2r_0}\big(q^{2+4u}q^{1.1}+q^{4+8u}q^{-10u}\big)=O(\rho^{-2r_0}q^{4-2u}).
\end{equation*}

Similarly, as $|E|\le q^{3.01}$, by~\eqref{eq:mix} there are at most $O(q^4|E|/q^{4.04})=O(q^{2.97})=o(s)$ points $x$ with $|H_x\cap E|>q^{2.02}$. For the second class use Lemma~\ref{lem:over}\textup{(i)} and~\eqref{eq:general-cov} when $\theta_{yz}\ge q^{-10u}$, and~\eqref{eq:cov} otherwise. The variance is at most $C\rho^{-2r_0}(q^{2.02+1.1}+q^{4.04-2ur_0})=O(\rho^{-2r_0}q^{4-2u})$.

Finally, fix $y$ in the third class. Since $\theta_{yz}\le\lambda_y\le2$, for $a=2^jq^{-10u}\le2$ with $j\ge0$, Lemma~\ref{lem:over}\textup{(ii)} gives
\begin{equation*}
\sum_{\substack{z\in V\setminus(P_0\cup E)\\a\le\theta_{yz}<2a}}\theta_{yz}^{r_0}\le\frac{24}{a}(2a)^{r_0}.
\end{equation*}
The sum of these bounds is $O(1)$ since $r_0>1$ is fixed. The sum of $\theta_{yz}^{r_0}$ over all $z$ with $\theta_{yz}<q^{-10u}$ is at most $nq^{-10ur_0}=o(1)$. The sum of $q^{-2ur_0}$ over all $z$ is also $o(1)$. Summing~\eqref{eq:cov} over $y$ now gives a variance of $O(\rho^{-2r_0}|H_x\cap W|)$ for the third sum. By Cauchy--Schwarz the variance of $T_x$ is at most three times the sum of the three variances. The two exceptional sets depend only on $S$ and together have size $O(q^{3-5u}+q^{2.97})=o(s)$, uniformly in $W$ and $\rho$.
\end{proof}

\subsection{The initial sample}

Choose $0<\epsilon<10^{-6}$ so that $(1-2\epsilon)^{r_0}\ge0.99$, and choose $\tau>0$ so that $3\tau/\epsilon<10^{-5}$. For $0\le v\le\epsilon$, we have $0.99\le h_\rho(v)\le1$ for every $0<\rho\le1$, since $(1-e^{-\rho v})/(1-e^{-\rho})\le2v$. By~\eqref{eq:sparse}, $\sum_{y\in S}\lambda_y\le3\tau s$, so fewer than $10^{-5}s$ points $y\in S$ have $\lambda_y>\epsilon$.

Fix an odd integer $m>100/u$. Let $D\ge4/u$ be a sufficiently large absolute constant, chosen after $m,r_0,\epsilon,\tau$, and put $a_0=D(b+1)$ and $a_*=2L-a_0$. If $a_0\ge L$, the family $\{V\}$ satisfies Proposition~\ref{prop:describe} with $C=3D$, since $n\le2q^5\le q^3e^{3a_0}$. Henceforth assume $a_0<L$. In particular, $a_0<a_*$ and $b\le uL/4$.

\begin{lemma}\label{lem:initial}
Let $P=C_1(b+1)$, where $C_1$ is sufficiently large in terms of $D,r_0,\epsilon$. There is a sequence of $\lceil Pq\rceil$ points of $S$, with repetitions allowed, such that the set $W_0$ of all $y\in V$ for which at most $\epsilon P/2$ terms of the sequence belong to $H_y$ satisfies
\begin{equation}\label{eq:start}
|W_0|\le q^5e^{-a_0},\qquad |S\cap W_0|\ge0.99s,\qquad \max_{y\in W_0}\lambda_y\le L^2
\end{equation}
and
\begin{equation}\label{eq:pilot}
\sum_{\substack{y\in W_0\\\lambda_y>\epsilon}}\lambda_y(2|\lambda_y-1|)^{r_0}\le10^{-6}s.
\end{equation}
\end{lemma}

\begin{proof}
Choose the terms independently and uniformly from $S$. For each $y$, the number of terms in $H_y$ is binomial with mean $\lceil Pq\rceil\lambda_y/q$, which lies between $P\lambda_y$ and $2P\lambda_y$. By Markov's inequality, $\Pr(y\notin W_0)\le4\lambda_y/\epsilon$. Summing over $S$ gives $\mathbb E|S\setminus W_0|\le12\tau s/\epsilon$, so $\Pr(|S\setminus W_0|>0.01s)<0.01$.

If $\lambda_y>\epsilon$, the threshold $\epsilon P/2$ is at most half the mean. Hence the Chernoff bound gives $\Pr(y\in W_0)\le e^{-P\lambda_y/8}$. In particular, the probability that any $y$ with $\lambda_y>L^2$ belongs to $W_0$ is at most $ne^{-PL^2/8}=o(1)$. By~\eqref{eq:lambda}, at most $O(q^6/s)=O(q^3e^b)$ points satisfy $\lambda_y<1/2$. Since $a_0<L$ and $b\le uL/4$, this is $o(q^5e^{-a_0})$. The expected number of remaining points in $W_0$ is at most $ne^{-P/16}$, which is at most $0.01q^5e^{-a_0}$ for sufficiently large $C_1$.

For $v>\epsilon$ and $P\ge1$, we have $v(2|v-1|)^{r_0}e^{-Pv/8}\le C e^{-P\epsilon/16}(v-1)^2$, since $v|v-1|^{r_0-2}e^{-v/16}$ is bounded on $[0,\infty)$. Thus by~\eqref{eq:lambda}, the expectation of the left-hand side of~\eqref{eq:pilot} is at most $C e^{-P\epsilon/16}q^6/s\le C e^{-P\epsilon/16+2b}s$. Choosing $C_1$ large makes this at most $10^{-8}s$. Markov's inequality for the last two expectations and the union bound show that~\eqref{eq:start} and~\eqref{eq:pilot} hold simultaneously with positive probability.
\end{proof}

\subsection{Successive samples}

Fix $W_0$ as in Lemma~\ref{lem:initial}. Starting with $a_0$, let $a_{i+1}=\min\{2a_i,a_*\}$ whenever $a_i<a_*$. The sequence reaches $a_*$ after at most $1+\log_2(2L)$ steps. We will construct a set $W_i\subseteq W_0$ for each $a_i$. The estimate~\eqref{eq:pilot} will control the contribution of all $y\in W_i$ with $\lambda_y>\epsilon$ to the expected sum of $T_x$ over $x\in S$.

\begin{lemma}\label{lem:step}
Suppose $a_i<a_*$ and $W_i\subseteq W_0$ satisfies $|W_i|\le q^5e^{-a_i}$ and $|W_i\cap S|\ge0.9s$. Put $\rho=(i+1)^{-2}$ and $z_i=|\{y\in W_i:\lambda_y\le\epsilon\}|$. With $W=W_i$, take $m$ independent copies of the $r_0$ samples defining $T_x$. In each copy, use the same samples for all $x\in V$. Let $W_{i+1}$ consist of all $x\in W_0$ for which the median of the $m$ values of $T_x$ is less than $z_i/(2q)$. There is a choice of the samples with at most $10mr_0\rho q$ draws in total such that $|W_{i+1}|\le q^5e^{-a_{i+1}}$ and $|W_{i+1}\cap S|\ge0.9s$.
\end{lemma}

\begin{proof}
Fix all preceding choices and take the new samples independently of them. Write $Z_i=\{y\in W_i:\lambda_y\le\epsilon\}$, so $z_i=|Z_i|\ge(0.9-10^{-5})s\ge0.89s$. Let $\mu_x=\mathbb E T_x$ for one copy. Since $x\in H_y$ if and only if $y\in H_x$, we have
\begin{equation*}
\sum_{x\in S}\mu_x=\sum_{y\in W_i}|M_y|h_\rho(\lambda_y)
=\frac{s}{q}\sum_{y\in W_i}\lambda_yh_\rho(\lambda_y)
\le\frac{s}{q}(\epsilon z_i+10^{-6}s).
\end{equation*}
Indeed, $h_\rho(\lambda_y)\le1$ on $Z_i$, and on $W_i\setminus Z_i$ we use $h_\rho(\lambda_y)\le(2|\lambda_y-1|)^{r_0}$ and~\eqref{eq:pilot}. Since each $\mu_x$ is nonnegative, fewer than $0.001s$ points $x\in S$ have $\mu_x>z_i/(4q)$.

On the other hand, $\mu_x\ge0.99|H_x\cap Z_i|$. As $pq=1-1/n$, by~\eqref{eq:mix} there are only $O(q^4z_i/(z_i/q)^2)=O(q^6/z_i)$ points $x\in V$ with $|H_x\cap Z_i|<0.8z_i/q$. Every other $x$ satisfies $\mu_x\ge3z_i/(4q)$.

To estimate the variance, note that $p|W_i|\le q^4e^{-a_i}$. By~\eqref{eq:mix}, at most $O(q^4|W_i|/(q^4e^{-a_i})^2)=O(qe^{a_i})$ points $x\in V$ satisfy $|H_x\cap W_i|>3q^4e^{-a_i}$. Since $a_i\le2L-D(b+1)$ and $s\ge q^3e^{-b}$, there are at most $0.001s$ such points for $D$ sufficiently large. Exclude these points and the $o(s)$ exceptions in Lemma~\ref{lem:variance}. For any remaining $x$, Chebyshev's inequality and $z_i\ge0.89s$ give
\begin{align}
\Pr\big(|T_x-\mu_x|\ge z_i/(4q)\big)
&\le \frac{16q^2}{z_i^2}C_0\rho^{-2r_0}\big(3q^4e^{-a_i}+q^{4-2u}\big)\notag\\
&\le C_2(i+1)^{4r_0}e^{2b}\big(e^{-a_i}+q^{-2u}\big)\notag\\
&\le e^{-a_i/2}+q^{-u}.\label{eq:one}
\end{align}
To see the last inequality, recall that $a_i=2^iD(b+1)$ before termination. Choose $D$ so large that $\log C_2+4r_0\log(i+1)+2b\le2^{i-1}D(b+1)$ for every $i\ge0$ and $b\ge0$. For the second term, $2b\le uL/2$ and $(i+1)^{4r_0}=q^{o(1)}$ uniformly for $i\le1+\log_2(2L)$.

If the median differs from $\mu_x$ by at least $z_i/(4q)$, at least half of the copies have this property. By independence and~\eqref{eq:one}, the probability of this event is at most
\begin{equation*}
2^m(e^{-a_i/2}+q^{-u})^{m/2}\le 2^{3m/2}(e^{-ma_i/4}+q^{-um/2})\le e^{-4a_i}+q^{-6},
\end{equation*}
where the last inequality holds for sufficiently large $D$ and $q$ since $m>100/u$ and $a_i\ge D$.

At every step we test all points of $W_0$, so a point omitted from $W_i$ may belong to $W_{i+1}$. To bound $\mathbb E|S\setminus W_{i+1}|$, we count at most $0.01s$ points outside $W_0$ by~\eqref{eq:start}, at most $0.001s$ with $\mu_x>z_i/(4q)$ and at most $0.001s+o(s)$ exceptions to~\eqref{eq:one}. Each remaining point of $S$ is omitted with probability at most $e^{-4a_i}+q^{-6}$. Hence $\mathbb E|S\setminus W_{i+1}|<0.02s$.

For the size of $W_{i+1}$, use instead the lower bound on $\mu_x$ for points of $V$. This gives
\begin{equation*}
\mathbb E|W_{i+1}|\le O(q^6/z_i)+O(qe^{a_i})+o(s)+n(e^{-4a_i}+q^{-6})<0.1q^5e^{-a_{i+1}}.
\end{equation*}
Indeed, $q^6/z_i=O(q^3e^b)$ and $qe^{a_i}\le q^3e^{-D(b+1)}$, while $q^5e^{-a_{i+1}}\ge q^3e^{D(b+1)}$. Also, $a_{i+1}\le2a_i$ implies $ne^{-4a_i}\le2e^{-2D}q^5e^{-a_{i+1}}$. Thus a sufficiently large fixed $D$ works uniformly in $i$ and $b$.

The expected total number of draws is $mr_0\rho q$. By Markov's inequality the probabilities of violating the required bounds on $|S\setminus W_{i+1}|$, $|W_{i+1}|$ and the number of draws are at most $0.2$, $0.1$ and $0.1$, respectively. This proves the lemma.
\end{proof}

\begin{proof}[Proof of Proposition~\ref{prop:describe}]
Choose $D$ as in Lemma~\ref{lem:step} and then $C_1$ as in Lemma~\ref{lem:initial}. Starting from~\eqref{eq:start}, apply Lemma~\ref{lem:step} successively until $a_i=a_*$. The final set contains at least $0.9s$ points of $S$ and has size at most $q^5e^{-a_*}=q^3e^{D(b+1)}$.

It remains to count the possible final sets as $S$ varies. Record the initial sequence and, for each step, the integer $z_i$ and the $mr_0$ sample sequences with their lengths. Given $s$, we recover $W_0$ from the initial sequence. At step $i$, $W_i$ and the samples determine all values of $T_x$, and $z_i$ determines the threshold. Thus we can recover $W_{i+1}$ without knowing $S$. The total number of draws is at most $\lceil Pq\rceil+10mr_0q\sum_{i\ge0}(i+1)^{-2}=O(q(b+1))$. Each draw can be specified by $O(L)$ bits, and the sample lengths and integers $z_i$ together require $O(L\log L)$ bits. Thus there are at most $\exp(O(qL(b+1)))$ possible records. Taking all resulting sets of size at most $q^3e^{D(b+1)}$ gives the required family.
\end{proof}

\section{Counting independent sets}\label{sec:count}

Fix $\tau$ as in Proposition~\ref{prop:describe} and choose a realization $G$ satisfying Proposition~\ref{prop:cuts} for this $\tau$, with $\eta<1/32$. The graph $G$ is $K_4$-free and regular of degree $q^3(q+1)/2$. In view of the spectral bound in Proposition~\ref{prop:cuts}\textup{(i)}, it remains to prove~\eqref{eq:count}.

Fix an ordering of $V$ to break ties. Given an independent set $I$ in $G$, start with $F=\varnothing$ and $R=V$. At each step write $r=|R|$ and stop if $r<q^{3-u/2}$ or $\Delta(G[R])\le\eta r/q$. Otherwise let $v$ be the first vertex of maximum degree in $G[R]$. If $v\notin I$, delete $v$ from $R$. If $v\in I$, add $v$ to $F$ and delete $v$ and all its neighbors from $R$.

At termination, call $F$ the \emph{fingerprint} of $I$ and put $f=|F|$ and $r=|R|$. Then $F\subseteq I$, $I\setminus F\subseteq R$ and $e_G(F,R)=0$. Moreover, $F$ determines $R$. Indeed, at each step the selected vertex belongs to $I$ if and only if it belongs to the final $F$, so the same procedure with $F$ in place of $I$ gives the same sequence of deletions.

Each time a vertex is added to $F$, the new size of $R$ is at most $1-\eta/q$ times its previous size. If $f\ge1$, just before the last such step we have $1\le n(1-\eta/q)^{f-1}$. Hence $f\le1+(q/\eta)\log n\le BqL$ for some absolute constant $B$. If $r\ge10q^3$, then at termination every vertex of $R$ has at most $\eta r/q<r/(32q)$ neighbors in $R$. Applying Proposition~\ref{prop:cuts}\textup{(i)} to $R$ gives $r<100q^6/r\le r$, a contradiction. Thus $r<10q^3$.

\begin{lemma}\label{lem:record}
For fixed $r\ge1$ and $f\ge0$, the number of possible fingerprints $F$ is at most
\begin{equation}\label{eq:fcount}
\exp\big(C_3qL(b(r)+1)\big)\frac{(q^3)^f}{f!},
\end{equation}
where $C_3$ is an absolute constant.
\end{lemma}

\begin{proof}
Write $b=b(r)=\max\{0,\log(q^3/r)\}$. If $r<q^{3-u/2}$, then $b>uL/2$. In this case $\binom nf\le(2q^5)^f/f!$ gives~\eqref{eq:fcount}, since $f\log(2q^2)=O(qL(b+1))$ by $f\le BqL$.

Suppose $r\ge q^{3-u/2}$. We construct a family of at most $\exp(C_4qL(b+1))$ sets $W$, each of size at most $q^3\exp(C_4(b+1))$, such that each possible $R$ meets some $W$ in at least $r/4$ points. Take all $n$ sets $D(\ell)$ and all members of $\mathcal W_s$ for integers $r/3\le s\le r$. The families $\mathcal W_s$ are defined since $r/3\ge q^{3-u}$ for large $q$. The size bounds follow from $|D(\ell)|=(q+1)(1+q^2)$, Proposition~\ref{prop:describe}, $b(s)\le b+\log3$ and $r<10q^3$.

At termination $\Delta(G[R])\le\eta r/q$. If no $D(\ell)$ contains at least half of $R$, Proposition~\ref{prop:cuts}\textup{(ii)} gives $S\subseteq R$ of size $s\ge r/3$ with $\max_c|S\cap B(c)|\le q^{1.8}$ and $e_J(S)\le\tau s^2/q$. Since $H_y$ consists of $y$ and its neighbors in $J$, we have $\sum_{y\in S}|S\cap H_y|=s+2e_J(S)\le3\tau s^2/q$ for large $q$. By Proposition~\ref{prop:describe}, some $W\in\mathcal W_s$ satisfies $|W\cap R|\ge |W\cap S|\ge0.9s\ge r/4$.

For each $F$ choose one such $W$ for the corresponding $R$. Fix $W$ and let $\mathcal F_W$ be the family of sets $F$ assigned to $W$. Assume $\mathcal F_W\ne\varnothing$. Make $\lceil200qL\rceil$ independent uniform draws from $W$ with replacement, and let $U$ be the set of vertices having no neighbor among the draws.

Fix $F\in\mathcal F_W$ and write $S'=W\cap R$. The probability that every draw belongs to $S'$ is $(|S'|/|W|)^{\lceil200qL\rceil}\ge\exp(-C_5qL(b+1))$, since $|S'|\ge r/4\ge q^3e^{-b}/4$. Conditional on this event, $F\subseteq U$ by $e_G(F,R)=0$, and the draws are independent and uniform on $S'$. Since $|S'|\ge r/4$, Proposition~\ref{prop:cuts}\textup{(i)} gives at most $400q^6/r$ vertices with fewer than $|S'|/(32q)$ neighbors in $S'$. The conditional probability that some vertex with at least $|S'|/(32q)$ neighbors in $S'$ belongs to $U$ is at most $n(1-1/(32q))^{\lceil200qL\rceil}\le nq^{-25/4}=o(1)$. Thus in the original experiment on $W$,
\begin{equation*}
\Pr\big(F\subseteq U,\ |U|\le 400q^6/r\big)\ge\tfrac12\exp(-C_5qL(b+1)).
\end{equation*}

Although $S'$ depends on $F$, the unconditional distribution of $U$ depends only on $W$. We may therefore sum this inequality over $\mathcal F_W$. For each outcome with $|U|\le 400q^6/r$, at most $\binom{|U|}{f}$ members of $\mathcal F_W$ are contained in $U$. It follows that
\begin{equation*}
\tfrac12|\mathcal F_W|\exp(-C_5qL(b+1))\le\frac{(400q^6/r)^f}{f!}.
\end{equation*}
Summing over $W$ and using $q^6/r\le q^3e^b$ and $f\le BqL$ proves~\eqref{eq:fcount}.
\end{proof}

\begin{proof}[Proof of Theorem~\ref{thm:count}]
Choose $A_0>2B+2C_3+1$ and let $k=\lceil A_0qL\rceil$. For each independent $k$-set $I$, we have $r\ge k-f>0$. For fixed $r,f$, each possible $F$ determines $R$, and there are at most $\binom{r}{k-f}$ choices for $I\setminus F$. By Lemma~\ref{lem:record} and $r\le10q^3e^{-b(r)}$, the number of such $I$ is at most
\begin{equation*}
\frac{(q^3)^k}{k!}\binom{k}{f}10^k\exp\big(C_3qL(b(r)+1)-b(r)(k-f)\big).
\end{equation*}
Since $k-f\ge C_3qL$, the exponent is at most $C_3qL$. Summing over $f$ and the at most $10q^3$ values of $r$ gives $i_k(G)\le10q^3\cdot20^ke^{C_3qL}(q^3)^k/k!$. Now $k!\ge(k/e)^k$ and $qL=O(k)$, which gives~\eqref{eq:count} for an absolute constant $C$.
\end{proof}

\Needspace{10\baselineskip}
\section*{Acknowledgements}

Chong Shangguan is supported by the National Natural Science Foundation of China under Grant Nos.~12571352 and 12231014, and the Fundamental Research Funds for the Central Universities.

The author obtained the proofs in this paper through many rounds of discussion with OpenAI's ChatGPT (GPT-6.3 Astra). While digesting the proofs and revising the manuscript, the author got very little sleep and had very little else to digest. He did, however, remember to drink water.

The author considered spending a few more days polishing this manuscript before posting it. On several occasions in the past, however, he and other researchers had independently obtained the same result, and the others had posted their work online first. This time, he decided, the polishing could wait.

The author takes full responsibility for the content and correctness of this manuscript.

\Needspace{9\baselineskip}

\end{document}